\documentclass{amsart}
\usepackage{amsmath,amssymb,amsthm}
\usepackage{hyperref}

\newcommand{\N}{\mathbb{N}}
\newcommand{\R}{\mathbb{R}}
\newcommand{\F}{\mathcal{F}}
\newcommand{\norm}[1]{\lVert #1\rVert}
\newcommand{\qtq}[1]{\quad\text{#1}\quad}
\newcommand{\eps}{\varepsilon}

\DeclareMathOperator{\prob}{\mathbb{P}}
\DeclareMathOperator{\E}{\mathbb E}
\let\Re=\undefined\DeclareMathOperator{\Re}{Re}

\newtheorem{thm}{Theorem}[section]
\newtheorem{lem}[thm]{Lemma}
\newtheorem{definition}[thm]{Definition}

\numberwithin{equation}{section}

\title[Small-data scattering for a stochastic NLS]{Well-posedness and small-data scattering for\\mass-critical NLS with stochastic nonlinearity}
  
\author{Reika Fukuizumi}
\address{Reika Fukuizumi, Department of Mathematics, School of Fundamental
Science and Engineering, Waseda University, Tokyo 169-8555, Japan}
\email{fukuizumi@waseda.jp}

\author{Rowan Killip}
\address{CEREMADE, Universit\'e Paris Dauphine--PSL, 75016 Paris, France}
\email{killip@ceremade.dauphine.fr}

\author{Monica Vi\c{s}an}
\address{Institute of Science and Technology Austria,\newline
Am Campus 1, 3400 Klosterneuburg, Austria}
\email{Monica.Visan@ist.ac.at}

\date{}

\begin{document}
\begin{abstract}
We consider the one-dimensional nonlinear Schr\"odinger equation where the coupling of the cubic nonlinearity is given by white noise. This equation is critical with respect to the mass-preserving scaling. For small initial data in the critical space $L^2(\R)$, we prove well-posedness, global space-time bounds, and scattering.\end{abstract}

\maketitle

\section{Introduction}

The nonlinear Schr\"odinger equation
\begin{equation}\label{NLS0}
 i \tfrac{d\ }{dt} u = -b\Delta u + g |u|^{2}u
\end{equation}
is frequently used to model the propagation of pulses in (single-mode) optical fibers; see \cite{Ag}.  Here $t$ represents distance along the fiber, while $\Delta$ denotes the Laplacian in $x\in\R$. The variable $x$ measures arrival time relative to propagation at the speed of light in the medium.

Each of the terms on RHS\eqref{NLS0} represents a distinct physical effect:  The first represents linear dispersion, that is, variation of the refractive index with respect to changes in frequency.  The second term captures variations of the refractive index due to changes in optical intensity.  The real-valued coefficients $b$ and $g$ are bulk properties of the material; for inhomogeneous fibers, they depend on the position $t$ along the fiber.

Simulated by works such as \cite{dBD,dt,G,M}, a considerable body of results has been developed for the case that $g$ is constant and $b(t)$ is a stochastic process, with particular emphasis on the case where $b(t)$ is given by white noise.


In this paper, we wish to consider the reverse scenario, where $b$ is constant and the nonlinear coupling $g(t)$ is given by white-noise:
\begin{equation}\label{eq:StrNLS}
 i d u=-\Delta u \,d t+|u|^{2}u\circ d\beta(t) .
\end{equation}
Here $\beta$ is a real-valued Brownian motion defined over a standard stochastic basis $(\Omega,\F,(\F_t)_{t\ge0},\prob)$ and $\circ$ denotes the Stratonovich product.

There is also the possibility of considering the model where both $b(t)$ and $g(t)$ are stochastic processes.  Such a model was derived in \cite{GA} and the modulational stability of continuous wave (as opposed to pulse) propagation was studied.

In addition to the foregoing, 
our curiosity in studying \eqref{eq:StrNLS} was also stimulated by other recent investigations of nonlinear Schr\"odinger equations with highly irregular space-dependent nonlinearities, particularly, \cite{Sprinkled1,Sprinkled2,Sprinkled3,Ntek}.  Another further attraction of this model is the mathematical subtleties that arise from its scaling criticality.
  
One of the key features of \eqref{NLS0}, which we will see is inherited by \eqref{eq:StrNLS}, is the conservation of total optical intensity:
\begin{equation}\label{mass}
 \int |u(t,x)|^2\,dx .
\end{equation}
Following the tradition in the study of NLS, we will refer to this as the \emph{mass} of the solution.   Both the physical significance of this quantity and the lack of other conserved quantities compel us to consider \eqref{eq:StrNLS} with initial data $u_0\in L^2(\R)$.

The scaling symmetry has long served as a bellwether for the well-posedness of nonlinear Schr\"odinger equations.  Direct computation shows that \eqref{eq:StrNLS} is invariant under the scaling
\[
 u_\lambda(t,x)=\lambda^{1/2}u(\lambda^2t,\lambda x) \qtq{and}
 \beta_\lambda(t)=\lambda^{-1}\beta(\lambda^2t) \qtq{with} \lambda>0,
\]
which preserves both the distribution of the Brownian motion and the mass of the solution.  In this way, we see that our model is \emph{mass-critical}.

In the constant-coefficient case, the mass-critical NLS takes the two forms
\begin{equation}\label{mcNLS}
 i \tfrac{d\ }{dt} u = -\Delta u \pm |u|^{4}u.
\end{equation}
With a plus sign, the model is defocusing; with a minus, it is focusing. As the culmination of major developments, Dodson proved that the defocusing model \eqref{mcNLS} is globally well-posed in $L^2(\R)$ and that the focusing model is well-posed for mass below the known blow-up threshold; see \cite{Dod,Dod-}.  As an integral part of this proof, it is shown that solutions admit global space-time bounds and so scatter as $t\to\pm\infty$.

As in many works on scaling-critical dispersive equations, the base step in Dodson's argument is well-posedness, global space-time bounds, and scattering for small initial data.  The purpose of this note is to prove the analogous assertions for \eqref{eq:StrNLS}; see Theorem~\ref{thm:smalldataglobal}.

While parallels with the non-random quintic NLS encourage the expectation of scattering,  one should also remember that scattering \emph{never} holds for the non-random cubic NLS; see \cite{Barab}.  The moral here is that the additional cancellations arising from the fluctuating sign of the nonlinearity in \eqref{eq:StrNLS} suppress the logarithmic phase correction typically associated with the cubic nonlinearity.

Before stating our main results, we must first clarify our notion of solution.  Throughout our analysis, it is convenient to recast \eqref{eq:StrNLS} in the equivalent It\^o form:
\begin{equation}\label{eq:ItoNLS}
 i d u + \Delta u\,d t = -\tfrac i2|u|^4u\, d t + |u|^2u \,d\beta(t).
\end{equation}
We adopt a notion of solution centered on the Duhamel formulation \eqref{eq:Duhamel}:

\begin{definition}
A local solution $u$ to \eqref{eq:ItoNLS} is a progressively measurable process on a random time interval $[0, \tau]$, where $\tau$ is a stopping time, satisfying $u\in C_t([0,\tau]; L^2(\R))$ almost surely, $u\in L^6(\Omega; L^6_{t,x}([0,\tau]\times\R))$, and
\begin{align}\label{eq:Duhamel}
 u(t)&=e^{it\Delta}u_0-\tfrac12\int_0^t e^{i(t-s)\Delta} \bigl(|u|^4u\bigr)(s)\,ds\notag\\
 &\qquad\qquad -i\int_0^t e^{i(t-s)\Delta} \bigl(|u|^2u\bigr)(s)\,d\beta(s)
\end{align}
almost surely in $L^2(\R)$ for any $t\in[0,\tau]$.
\end{definition}

The existence of such unique local solutions was demonstrated by Hornung \cite{hornung}; indeed, this work treated a wider class of models with both deterministic and stochastic mass-critical and mass-subcritical nonlinearities. We will revisit this result in our setting in order to highlight additional properties of these solutions that are important for our discussion of global existence and scattering:

\begin{thm}[Local well-posedness]\label{thm:local}
There exist constants $\eta_0>0$ and $C<\infty$ with the following property: If $u_0\in L^2(\R)$, $0<\eta\le\eta_0$, and $T_0>0$ satisfy
$$
\norm{e^{it\Delta}u_0}_{L^6_{t,x}([0, T_0]\times\R)}\le\eta,
$$
then there exist an almost surely positive stopping time $\tau$ and a unique solution $u$ to \eqref{eq:ItoNLS} up to $T_0\wedge\tau$ such that
\begin{align}\label{local prop}
 u\in C_t([0,T_0\wedge\tau];L^2(\R)) \qtq{and}  \norm{u}_{L^6_{t,x}([0,T_0\wedge\tau]\times\R)}\le 2\eta \quad\text{almost surely}.
\end{align}
Moreover, for all $t\in [0, T_0\wedge \tau]$ we have
\begin{align}\label{mass conserv 1}
\|u(t)\|_{L^2_x} = \|u_0\|_{L^2_x} \quad\text{almost surely}
\end{align}
and 
\begin{align}\label{11:45}
\prob(\tau< T_0)\le C\eta^{12}.
\end{align}
\end{thm}

Note that by the Strichartz estimates recorded in Lemma~\ref{L:Strichartz}, the monotone convergence theorem guarantees that for any  data $u_0\in L^2(\R)$, there exists a time $T_0=T_0(u_0, \eta_0)$ (depending on the \emph{profile} of $u_0$ rather than its $L^2$ norm) such that 
\begin{align}\label{small S}
\norm{e^{it\Delta}u_0}_{L^6_{t,x}([0, T_0]\times\R)}\le\eta_0.
\end{align}

As Theorem~\ref{thm:local} treats arbitrary deterministic initial data $u_0\in L^2(\R)$, it also applies to random initial data that is independent of the Brownian motion.

Our goal in this paper is to prove global well-posedness, space-time bounds, and almost sure scattering for \eqref{eq:ItoNLS} for small initial data. Global well-posedness for this model was posed as an open question in \cite[Remark 4.3]{hornung}.

\begin{thm}[Small-data global well-posedness and scattering] \label{thm:smalldataglobal}
\leavevmode\hfil There exists~a 
constant $m_*>0$ such that for every $u_0\in L^2(\R)$ with $\norm{u_0}_2\le m_*$, the equation \eqref{eq:ItoNLS} has a unique global solution such that almost surely,
\begin{align}\label{global prop}
 u\in C_t([0,\infty);L^2(\R))\cap L^6_{t,x}([0,\infty)\times\R) \qtq{and}
 \norm{u(t)}_{L_x^2}=\norm{u_0}_{L_x^2}
\end{align}
for all $t\geq 0$. Moreover, there is an $L^2(\R)$-valued random variable $u_+$ so that
\begin{equation}\label{eq:scattering}
 \lim_{t\to\infty}\, \|u(t)-e^{it\Delta}u_+\|_{L_x^2}=0 \quad\text{almost surely}.
\end{equation}
Finally, for solutions driven by the same Brownian motion, $L^2$-convergence of the initial data implies convergence of the corresponding solutions in probability in $C_t([0,\infty);L^2(\R))\cap L^6_{t,x}([0,\infty)\times\R)$, as well as convergence in probability of the scattering states $u_+$ in $L^2(\R)$.
\end{thm}

\subsection*{Acknowledgements}
R. F. was supported by JSPS KAKENHI grant numbers JP23K25776 and JP25H00593; she is also grateful for the hospitality of the UCLA Mathematics Department where much of this work was completed.  R. K. was supported by NSF grant DMS-2452346 and the project \href{https://doi.org/10.67599/ANR-25-CFFS-0004}{doi.org/10.67599/ANR-25-CFFS-0004} ``PhysMathEDPInteg'' of the France 2030 program.  M. V. was supported, in part, by NSF grant DMS-2348018.

\section{Preliminaries}
We use the notation $A\lesssim B$ to denote $A\leq CB$ for some absolute constant $C>0$, which may change from line to line.  We write $\langle \cdot,\cdot\rangle$ for the standard $L^2$ inner product, complex linear in the second argument. 

To control the deterministic terms in the equation, we will employ the following well-known Strichartz estimates:
\begin{lem}[Strichartz estimates, \cite{GinibreVelo, KeelTao, Strichartz}]\label{L:Strichartz} For any $f\in L^2(\R)$,
\[
\|e^{it\Delta}f\|_{C_t L_x^2(\R\times\R)} + \|e^{it\Delta}f\|_{L_{t,x}^6(\R\times\R)}\lesssim \|f\|_{L^2}. 
\]
Given $T>0$ and $F\in L_{t,x}^{6/5}([0,T]\times\R)$, we have
\begin{align*}
\biggl\| \int_{0}^t e^{i(t-s)\Delta}F(s)\,ds \biggr\|_{C_t L_x^2([0,T]\times\R)} &+ \, \biggl\| \int_{0}^t e^{i(t-s)\Delta}F(s)\,ds \biggr\|_{L_{t,x}^6([0,T]\times\R)}\\
&\qquad \qquad \lesssim \|F\|_{L_{t,x}^{\frac65}([0,T]\times\R)},
\end{align*}
with the implicit constant independent of $T$.
\end{lem}

To control the stochastic term in the equation, we will use stochastic Strichartz estimates due to Brze\'zniak and Millet \cite{BM}; see also \cite[Proposition 2.3]{hornung}.  We have chosen to include a short proof of the two estimates we need, both for completeness and to illustrate the possibility of establishing them employing only the scalar form of the Burkholder--Davis--Gundy inequality.

\begin{lem}\label{L:stochastic}
Given $T>0$ and a  progressively measurable process $F$, let
$$
N_F(t):=\int_0^t e^{i(t-s)\Delta} F(s)\,d\beta(s) \qtq{for} t\in[0,T].
$$
Then
\begin{align}
\E\Bigl[\norm{N_F}_{L^6_{t,x}([0,T]\times\R)}^6\Bigr]&\lesssim  \E \Bigl[\|F\|_{L_{t,x}^2([0,T]\times\R)}^6\Bigr],\label{BM1}\\
\E \Bigl[ \norm{N_F}_{C_t([0, T];L_x^2)}^2\Bigr] &\lesssim  \E \Bigl[\|F\|_{L_{t,x}^2([0,T]\times\R)}^2\Bigr],\label{BM2}
\end{align}
with the implicit constants independent of $T$. 
\end{lem}

\begin{proof}
Whenever the right-hand side of \eqref{BM1} is finite, 
$$
\varsigma\mapsto \int_0^\varsigma\bigl[ e^{i(t-s)\Delta}F(s)\bigr](x) \, d\beta(s)
$$
is a continuous martingale for a.e.~$x\in \R$. An application of the scalar Burkholder--Davis--Gundy inequality then yields
\[
 \E\left[\Bigl|\int_0^t \bigl[e^{i(t-s)\Delta} F(s)\bigr](x)\,d\beta(s) \Bigr|^6\right]\lesssim \E\left[ \Bigl(\int_0^t\bigl|e^{i(t-s)\Delta}F(s)\bigr|^2(x)\,ds\Bigr)^3
 \right].
\]
Integrating with respect to time and space and using Tonelli's theorem, we get
\[
 \E \Bigl[\norm{N_F}_{L^6_{t,x}([0,T]\times\R)}^6\Bigr] \lesssim \E \left[\Bigl\| \int_0^t \bigl|e^{i(t-s)\Delta}F(s)\bigr|^2\,ds\Bigr\|^3_{L^3_{t,x}([0, T]\times\R)}\right].
\]
To continue, we use Minkowski's inequality, followed by Lemma~\ref{L:Strichartz} and unitarity of the Schr\"odinger propagator:
\begin{align*}
 \E \Bigl[\norm{N_F}_{L^6_{t,x}([0,T]\times\R)}^6\Bigr] & \lesssim \E\left[ \Bigl( \int_0^T\bigl\|e^{i(t-s)\Delta}F(s)\bigr\|_{L^6_{t,x}([0,T]\times\R)}^2\, ds \Bigr)^3 \right]\\
&\lesssim \E \left[ \Bigl( \int_0^T\|e^{-is\Delta}F(s)\|_{L^2_x}^2\, ds \Bigr)^3 \right]\\
&\lesssim\,\E \left[\|F\|_{L_{t,x}^2([0,T]\times\R)}^6\right].
\end{align*}

This completes the proof of \eqref{BM1}. The proof of \eqref{BM2} is similar. Whenever the right-hand side of \eqref{BM2} is finite, 
$$
t\mapsto \int_0^t\bigl[ e^{-is\Delta}F(s)\bigr](x) \, d\beta(s)
$$
defines an almost surely continuous martingale for a.e. $x\in \R$. Applying the Burkholder--Davis--Gundy inequality yields
\[
 \E\left[\sup_{0\leq t\leq T}\, \Bigl|\int_0^t \bigl[e^{-is\Delta} F(s)\bigr](x)\,d\beta(s) \Bigr|^2\right]
 \lesssim \E\left[\int_0^T\bigl|e^{-is\Delta}F(s)\bigr|^2(x)\,ds \right].
\]
Integrating in the space variable and using the unitarity of the propagator, we then infer
\begin{align}\label{182}
 \E\left[ \Bigl\| \sup_{0\leq t\leq T}\, \Bigl| \int_0^t \bigl[e^{-is\Delta} F(s)\bigr](x)\,d\beta(s) \Bigr| \Bigr\|_{L^2_x}^2\right]
&\lesssim \E\left[ \int_0^T\bigl\|e^{-is\Delta}F(s)\bigr\|_{L_x^2}^2\, ds \right]\\
&\lesssim\,\E \left[\|F\|_{L_{t,x}^2([0,T]\times\R)}^2\right]. \notag
\end{align}
Using this maximal function bound, we may apply the dominated convergence theorem to transfer continuity for almost every $(\omega,x)$ to almost sure continuity with values in $L^2_x$. 

The bound \eqref{182} also proves that $e^{-it\Delta} N_F \in L^2_\omega L^\infty_t L^2_x$.  Claim \eqref{BM2} then follows from strong continuity and unitarity of the Schr\"odinger propagator.
\end{proof}

\section{Proof of Theorem~\ref{thm:local}}
Let $\eta_0$ be a small constant to be chosen later. Fix $u_0\in L^2(\R)$, $0<\eta\leq \eta_0$, and $T_0>0$ such that
\begin{align}\label{small ev}
\|e^{it\Delta}u_0\|_{L_{t,x}^6([0,T_0]\times\R)}\leq \eta.
\end{align}

To construct the local-in-time solution, we use the standard trick of truncating the equation to prevent the $L_{t,x}^6$ norm of the solution from becoming too large; see, for example, \cite{dt, hornung} and the references therein.
To this end, let $\theta:[0, \infty)\to [0,1]$ be a smooth cutoff such that $\theta\equiv 1$ on $[0,1]$, $\theta\equiv 0$ on $[2,\infty)$, and $|\theta'|\leq 2$. Define
$$
 \theta_{\eta}(u)(t):=\theta\left(\tfrac{1}{2\eta}\|u\|_{L_{t,x}^6([0,t]\times\R)}\right)
$$
and consider the truncated equation
\begin{equation}\label{eq:Itocut}
\begin{cases}
idu+ \Delta u\,dt= -\tfrac i2 \theta_\eta^{30} (u)|u|^4u\,dt+\theta_\eta^{15}(u) |u|^2u\,d\beta\\
u(0)=u_0.
\end{cases}
\end{equation}
We start by constructing solutions to \eqref{eq:Itocut} by applying the contraction mapping theorem to its Duhamel formulation:
\begin{equation}\label{eq:Duhamelcut}
\begin{aligned}
 u(t)&=e^{it\Delta}u_0-\tfrac12\int_0^t e^{i(t-s)\Delta}\theta_\eta^{30}(u)(s)(|u|^4u)(s)\,ds\\
          &\qquad \qquad \, -i\int_0^t e^{i(t-s)\Delta} \theta_\eta^{15}(u)(s)(|u|^2u)(s)\,d\beta(s).
\end{aligned}
\end{equation}

Let $\mathcal B_{T_0}$ denote the following closed ball of progressively measurable processes:
$$
\mathcal B_{T_0}:=\Bigl\{ u\in L^6(\Omega; L_{t,x}^6([0,T_0]\times\R))\, :\, \|u\|_{L^6(\Omega; L_{t,x}^6([0,T_0]\times\R))}\leq 2\eta\Bigr\},
$$
endowed with the metric
$$
d(u,v):= \|u-v\|_{L^6(\Omega; L_{t,x}^6([0,T_0]\times\R))},
$$
under which $\mathcal B_{T_0}$ is complete. We define 
\begin{align*}
\Phi: u\mapsto e^{it\Delta}u_0&-\tfrac12\int_0^t e^{i(t-s)\Delta}\theta_\eta^{30}(u)(s)(|u|^4u)(s)\,ds\\
&-i\int_0^t e^{i(t-s)\Delta} \theta_\eta^{15}(u)(s)(|u|^2u)(s)\,d\beta(s).
\end{align*}
We will show that $\Phi$ is a contraction on $\mathcal B_{T_0}$. Throughout the proof, all spacetime norms will be over $[0,T_0]\times\R$, unless specified otherwise.


We start by verifying that $\Phi:\mathcal B_{T_0} \to \mathcal B_{T_0}$. For $u\in\mathcal B_{T_0}$, we use Lemma~\ref{L:Strichartz} and the H\"older inequality to bound
\begin{align*}
\|\Phi(u)-e^{it\Delta} u_0\|_{L^6_{t,x}}&\leq  C \| \theta_\eta^{30}(u)|u|^4u\|_{L^{\frac65}_{t,x}} +  \Bigl\| \int_0^t e^{i(t-s)\Delta} \theta_\eta^{15}(u)(s)(|u|^2u)(s)\,d\beta(s)\Bigr\|_{L^6_{t,x}}\\
&\leq C\|\theta_\eta(u)u\|_{L^6_{t,x}}^5 +  \Bigl\| \int_0^t e^{i(t-s)\Delta} \theta_\eta^{15}(u)(s)(|u|^2u)(s)\,d\beta(s)\Bigr\|_{L^6_{t,x}}\\
&\leq C(4\eta)^5 +  \Bigl\| \int_0^t e^{i(t-s)\Delta} \theta_\eta^{15}(u)(s)(|u|^2u)(s)\,d\beta(s)\Bigr\|_{L^6_{t,x}}.
\end{align*}
Using Lemma~\ref{L:stochastic}, we may bound
\begin{align*}
\E\left[ \Bigl\| \int_0^t e^{i(t-s)\Delta} \theta_\eta^{15}(u)(s)(|u|^2u)(s)\,d\beta(s)\Bigr\|_{L^6_{t,x}}^6\right]
&\lesssim \E\Bigl[ \|\theta_\eta^{15}(u)|u|^2u\|_{L^2_{t,x}}^6\Bigr]\\
&\lesssim \E\Bigl[\|\theta_\eta(u) u\|_{L_{t,x}^6}^{18}\Bigr]\lesssim (4\eta)^{18}.
\end{align*}
In this way, we obtain
\begin{align}\label{666}
\|\Phi(u)-e^{it\Delta} u_0\|_{L^6(\Omega; L_{t,x}^6)}\leq  C\bigl[(4\eta)^5 + (4\eta)^3\bigr],
\end{align}
for an absolute constant $C$ that is independent of $u_0, T_0$. Choosing $\eta_0$ small enough so that $4C[(4\eta_0)^4 + (4\eta_0)^2]\leq 1$ and recalling \eqref{small ev}, we find
$$
\|\Phi(u)\|_{L^6(\Omega; L_{t,x}^6)}\leq 2\eta.
$$
This proves that $\Phi: \mathcal B_{T_0}\to \mathcal B_{T_0}$.

Next, we verify that $\Phi$ is a contraction on $\mathcal B_{T_0}$. For $u,v\in \mathcal B_{T_0}$, we use Lemma~\ref{L:Strichartz} and the Holder inequality to bound
\begin{align}\label{3:45}
\|\Phi(u)-\Phi(v)\|_{L_{t,x}^6}&\lesssim\|\theta_\eta^{30}(u) |u|^4u - \theta_\eta^{30}(v)|v|^4v\|_{L_{t,x}^{\frac65}} \notag\\
&\quad +\Bigl\| \int_0^t e^{i(t-s)\Delta} \Bigl[\theta_\eta^{15}(u)|u|^2u-\theta_\eta^{15}(v)|v|^2v\Bigr](s)\,d\beta(s)\Bigr\|_{L^6_{t,x}}\notag\\
&\lesssim\bigl\|\theta_\eta^{6}(u) u - \theta_\eta^{6}(v) v\bigr\|_{L^6_{t,x}} \Bigl[\bigl\|\theta_\eta^{6}(u) u\bigr\|_{L_{t,x}^6}^4 +\bigl\| \theta_\eta^{6}(v) v\bigr\|_{L^6_{t,x}}^4\Bigr] \notag\\
&\quad +\Bigl\| \int_0^t e^{i(t-s)\Delta} \Bigl[\theta_\eta^{15}(u)|u|^2u-\theta_\eta^{15}(v)|v|^2v\Bigr](s)\,d\beta(s)\Bigr\|_{L^6_{t,x}}\notag\\
&\lesssim(4\eta)^4 \bigl\|\theta_\eta^{6}(u) u - \theta_\eta^{6}(v) v\bigr\|_{L^6_{t,x}} \\
&\quad +\Bigl\| \int_0^t e^{i(t-s)\Delta} \Bigl[\theta_\eta^{15}(u)|u|^2u-\theta_\eta^{15}(v)|v|^2v\Bigr](s)\,d\beta(s)\Bigr\|_{L^6_{t,x}}.\notag
\end{align}

To continue, we bound
\begin{align}\label{3:46}
\bigl\|\theta_\eta^{6}(u) u - \theta_\eta^{6}(v) v\bigr\|_{L^6_{t,x}}
&\leq \bigl\|\bigl[\theta_\eta^{6}(u)\wedge \theta_\eta^{6}(v)\bigr] (u-v)\bigr\|_{L^6_{t,x}}\notag \\
&\quad +  \bigl\|\bigl[\theta_\eta^{6}(u)-\theta_\eta^{6}(u)\wedge \theta_\eta^{6}(v)\bigr]u\|_{L^6_{t,x}}\notag\\
&\quad+  \bigl\|\bigl[\theta_\eta^{6}(v)-\theta_\eta^{6}(u)\wedge \theta_\eta^{6}(v)\bigr]v\|_{L^6_{t,x}}\notag\\
&\leq \|u-v\|_{L_{t,x}^6} + 6\bigl\|\theta_\eta(u)-\theta_\eta(u)\wedge \theta_\eta(v) \bigr\|_{L_t^\infty}\|\theta_\eta(u) u\|_{L_{t,x}^6}\notag\\
&\quad + 6\bigl\|\theta_\eta(v)-\theta_\eta(u)\wedge \theta_\eta(v) \bigr\|_{L_t^\infty}\|\theta_\eta(v) v\|_{L_{t,x}^6}\notag\\
&\leq \|u-v\|_{L_{t,x}^6}+ \tfrac{24}\eta \|u-v\|_{L_{t,x}^6} (4\eta)\notag\\
&\leq 97  \|u-v\|_{L_{t,x}^6},
\end{align}
where we used the fundamental theorem of calculus and $|\theta'|\leq 2$ in the penultimate line.

Using Lemma~\ref{L:stochastic} and arguing as in \eqref{3:46}, we may bound
\begin{align}\label{3:47}
& \E\left[\Bigl\|\int_0^t e^{i(t-s)\Delta} \Bigl[\theta_\eta^{15}(u)|u|^2u-\theta_\eta^{15}(v)|v|^2v\Bigr](s)\,d\beta(s)\Bigr\|_{L^6_{t,x}}^6\right]\notag\\
&\qquad\lesssim \E\Bigl[ \bigl\| \theta_\eta^{15}(u)|u|^2u-\theta_\eta^{15}(v)|v|^2v \bigr\|_{L_{t,x}^2}^6\Bigr]\notag\\
&\qquad \lesssim\E\Bigl[ \bigl\|\theta_\eta^{5}(u) u - \theta_\eta^{5}(v) v\bigr\|_{L^6_{t,x}}^6 \Bigl(\bigl\|\theta_\eta^{5}(u) u\bigr\|_{L_{t,x}^6}^{12} +\bigl\| \theta_\eta^{5}(v) v\bigr\|_{L^6_{t,x}}^{12}\Bigr)\Bigr]\notag\\
&\qquad\lesssim (4\eta)^{12} \E\Bigl[ \bigl\|\theta_\eta^{5}(u) u - \theta_\eta^{5}(v) v\bigr\|_{L^6_{t,x}}^6\Bigr]\notag\\
&\qquad\lesssim (4\eta)^{12} \E\Bigl[\|u-v\|_{L_{t,x}^6}^6\Bigr]\notag\\
&\qquad \lesssim (4\eta)^{12} d(u,v)^6.
\end{align}
Combining \eqref{3:45}, \eqref{3:46}, and \eqref{3:47}, we deduce
$$
d(\Phi(u), \Phi(v))\leq C \bigl[(4\eta)^4 +(4\eta)^2\bigr]d(u,v) \leq \tfrac12 d(u,v),
$$
provided $\eta_0$ is chosen sufficiently small. This proves that $\Phi$ is a contraction on $\mathcal B_{T_0}$. By the contraction mapping theorem, $\Phi$ has a unique fixed point $u\in \mathcal B_{T_0}$ which satisfies \eqref{eq:Duhamelcut}. 

Next we prove that $u\in C_tL_x^2$ almost surely. By Lemma~\ref{L:Strichartz}, we may bound
\begin{align*}
\|u\|_{C_tL_x^2}&\leq \|e^{it\Delta} u_0\|_{L^\infty_tL_x^2} + C \| \theta_\eta^{30}(u)|u|^4u\|_{L_{t,x}^{\frac65}}\\
&\quad+  \Bigl\| \int_0^t e^{i(t-s)\Delta} \theta_\eta^{15}(u)(s)(|u|^2u)(s)\,d\beta(s)\Bigr\|_{C_tL_x^2}\\
&\leq \|u_0\|_{L^2_x}+ C\|\theta_\eta(u)u\|_{L^6_{t,x}}^5 +  \Bigl\| \int_0^t e^{i(t-s)\Delta} \theta_\eta^{15}(u)(s)(|u|^2u)(s)\,d\beta(s)\Bigr\|_{C_tL_x^2}\\
&\leq\|u_0\|_{L^2_x}+ C(4\eta)^5 +  \Bigl\| \int_0^t e^{i(t-s)\Delta} \theta_\eta^{15}(u)(s)(|u|^2u)(s)\,d\beta(s)\Bigr\|_{C_tL_x^2}.
\end{align*}
By Lemma~\ref{L:stochastic}, 
\begin{align*}
\E\left[ \Bigl\| \int_0^t e^{i(t-s)\Delta} \theta_\eta^{15}(u)(s)(|u|^2u)(s)\,d\beta(s)\Bigr\|_{C_tL_x^2}^2\right]
&\lesssim \E\Bigl[ \|\theta_\eta^{15}(u)|u|^2u\|_{L^2_{t,x}}^2\Bigr]\\
&\lesssim \E\Bigl[\|\theta_\eta(u) u\|_{L_{t,x}^6}^{6}\Bigr]\lesssim (4\eta)^{6},
\end{align*}
and so
$$
\|u\|_{L^2(\Omega; C_tL_x^2)}\leq \|u_0\|_{L^2_x} + C\bigl[ (4\eta)^5 +(4\eta)^3\bigr].
$$
In particular, $u\in C_tL_x^2$ almost surely throughout the time of existence. 

Next we prove that the solution $u$ to \eqref{eq:Itocut} conserves mass. As the interaction variable $f(t)= e^{-it\Delta}u(t)$ satisfies
\begin{align*}
d f =  -\tfrac 12 e^{-it\Delta}[\theta_\eta^{30} (u)|u|^4u]\,dt-ie^{-it\Delta}[\theta_\eta^{15}(u) |u|^2u]\,d\beta,
\end{align*}
an application of It\^o's formula together with the unitarity of the Schr\"odinger propagator yields
\begin{align*}
d \|f\|_{L_x^2}^2 &= 2\Re \langle u,  -\tfrac 12[\theta_\eta^{30} (u)|u|^4u] \rangle \,dt +2\Re \langle u, -i[\theta_\eta^{15}(u) |u|^2u]\rangle\,d\beta \\
&\quad + \bigl\|e^{-it\Delta}[\theta_\eta^{15}(u) |u|^2u]\bigr\|_{L_x^2}^2\,dt\\
&=0.
\end{align*}
Invoking again the unitarity of the Schr\"odinger propagator, we obtain 
\[
 \|u(t)\|_{L_x^2} = \|u_0\|_{L_x^2} \quad\text{almost surely}.
\]

Now let
\[
 \tau:=\sup\bigl\{t\in [0,T_0]\,:\, \|u\|_{L_{t,x}^6([0,t]\times\R)}\leq 2\eta\bigr\}.
\]
Continuity of the norm implies that $\tau$ is a stopping time and $\tau>0$ almost surely. The solution $u$ to \eqref{eq:Itocut} is a solution to \eqref{eq:ItoNLS} on $[0, \tau]$ satisfying
\[
u\in C_t([0,\tau];L^2(\R)) \qtq{and}  \norm{u}_{L^6_{t,x}([0,\tau]\times\R)}\le 2\eta \quad\text{almost surely}
\]
and 
$$
\|u(t)\|_{L^2_x} = \|u_0\|_{L^2_x} \quad\text{almost surely for all $t\in [0, \tau]$.}
$$

To complete the proof of Theorem~\ref{thm:local}, it remains to show \eqref{11:45}. By \eqref{small ev}, the Markov inequality, and \eqref{666},
\begin{align*}
 \prob(\tau< T_0)&\leq\prob \left(  \|u\|_{L_{t,x}^6([0, T_0]\times\R)}\geq 2\eta\right)\\
 &\leq\prob \left(  \|u-e^{it\Delta}u_0\|_{L_{t,x}^6([0, T_0]\times\R)}\geq \eta\right)\\
 &\leq \eta^{-6} \E\,\Bigl[\|u-e^{it\Delta}u_0\|_{L_{t,x}^6([0, T_0]\times\R)}^6\Bigr] \\
 &\leq \eta^{-6}\bigl\{C\bigl[(4\eta)^5 + (4\eta)^3\bigr]\bigr\}^6\\
 &\leq C \eta^{12},
\end{align*}
for an absolute constant $C$. This completes the proof of Theorem~\ref{thm:local}. \qed

\section{Small data global well-posedness and scattering}
In this section, we complete the proof of our main result, Theorem~\ref{thm:smalldataglobal}.

We begin by choosing $0<\eta\le\eta_0$ sufficiently small so that $C\eta^{12}\leq\tfrac12$ in \eqref{11:45}.  We then choose $m_*>0$ small enough to absorb the implicit constants in Lemma~\ref{L:Strichartz} and so guarantee that
\begin{align}\label{small global ev}
  \|e^{it\Delta}u_0\|_{L_{t,x}^6([0,\infty)\times\R)}\leq\eta \qtq{whenever} \|u_0\|_{L_x^2}\leq m_*.
\end{align}

Our first goal is to show that if the initial data satisfies
$$
\|u_0\|_{L_x^2}\leq m_*
$$
then, almost surely, the solution $u$ to \eqref{eq:ItoNLS} is global and satisfies \eqref{global prop}. 

By \eqref{small global ev}, for each $T_0=n\in \N$, we may apply Theorem~\ref{thm:local} to obtain a stopping time $\tau_1^{(n)}$ and a unique local solution $u_1^{(n)}$ to \eqref{eq:ItoNLS} up to time $\tau_1^{(n)}\wedge n$ satisfying \eqref{local prop} and \eqref{mass conserv 1}. Sending $n\to \infty$ and invoking the uniqueness of solutions guaranteed by Theorem~\ref{thm:local}, we obtain an almost surely positive stopping time $\tau_1$ and a unique solution $u_1$ to \eqref{eq:ItoNLS} satisfying  
\begin{align}\label{p1}
 u_1\in C_t([0,T];L^2(\R)), \quad \norm{u_1}_{L^6_{t,x}([0,T]\times\R)}\le 2\eta,  \qtq{and}  \|u_1(t)\|_{L^2_x} = \|u_0\|_{L^2_x}
\end{align}
almost surely for all finite $0<T\leq \tau_1$ and $0\leq t\leq T$. Moreover, by \eqref{11:45} and our choice of $\eta$ we have
\begin{align*}
\prob(E_1)\leq \tfrac12 \qtq{where} E_1:= \{ \tau_1<\infty\}.
\end{align*}
Notice that on  $E_1^c$, the solution $u_1$ is global and 
\begin{align*}
\norm{u_1}_{L^6_{t,x}([0,\infty)\times\R)}\le 2\eta.
\end{align*}

On the set $E_1$, we define
$$
u_2(0):= u_1(\tau_1),
$$
which is $\mathcal F_{\tau_1}$-measurable.  By the conservation of mass in \eqref{p1} and the choice of $m_*$, we have
$$
 \|e^{it\Delta}u_2(0)\|_{L_{t,x}^6([0,\infty)\times\R)}\leq \eta.
$$
We may then apply Theorem~\ref{thm:local} with initial data $u_2(0)$ and random forcing
$$
d\beta_1(t) :=d\beta(t +\tau_1) \qtq{or equivalenlty,} \beta_1(t) =\beta(t+\tau_1)-\beta(\tau_1),
$$
which is independent of $\mathcal F_{\tau_1}$. 
Arguing as above, we find a stopping time $\tau_2$ and a unique solution $u_2$ to \eqref{eq:ItoNLS} with data $u_2(0)$ at time $t=0$ satisfying  
\begin{align*}
 u_2\in C_t([0,T];L^2(\R)), \quad \norm{u_2}_{L^6_{t,x}([0,T]\times\R)}\le 2\eta,  \qtq{and}  \|u_2(t)\|_{L^2_x} = \|u_0\|_{L^2_x}
\end{align*}
almost surely on $E_1$ for all finite $0<T\leq \tau_2$ and $0\leq t\leq T$. Moreover, by \eqref{11:45} and our choice of $\eta$ we have
\begin{align*}
\prob(E_2 \, \bigl| \, E_1)\leq \tfrac12 \qtq{where} E_2:= \{ \tau_1<\infty \text{ and } \tau_2<\infty\}.
\end{align*}

On $E_2^c\cap E_1$, the space-time function
\begin{align*}
u(t):= \begin{cases}u_1(t) &\qtq{for} 0\leq t \leq \tau_1\\
u_2(t-\tau_1)  &\qtq{for} \tau_1\leq t<\infty
\end{cases}
\end{align*}
yields a solution to \eqref{eq:ItoNLS} with initial data $u(0)= u_0$ that is global and almost surely satisfies
\begin{align}\label{S2}
\norm{u}_{L^6_{t,x}([0,\infty)\times\R)} \leq \norm{u_1}_{L^6_{t,x}([0,\tau_1]\times\R)} + \norm{u_2}_{L^6_{t,x}([0,\infty)\times\R)}\le 4\eta.
\end{align}

We proceed inductively. We define
$$
E_n:= \{ \tau_1<\infty, \ldots, \tau_n<\infty\}, \quad d\beta_n(t) := d\beta(t+ \tau_1+\ldots+\tau_n),
$$ 
and $u_{n+1}(t)$ to be the solution to \eqref{eq:ItoNLS} with initial data $u_{n+1}(0) := u_n(\tau_n)$ provided by Theorem~\ref{thm:local}. On each $E_n^c \cap E_{n-1}$ the function defined piecewise by
$$
u(t+\tau_1+\ldots+\tau_{k-1}):= u_k(t) \qtq{for} 0\leq t < \tau_k \qtq{with} 1\leq k\leq n \qtq{and} \tau_0:=0
$$
is a global solution to \eqref{eq:ItoNLS} with initial data $u(0)= u_0$ and
\begin{align}\label{S}
\norm{u}_{L^6_{t,x}([0,\infty)\times\R)}\le 2 n \eta \quad\text{almost surely}.
\end{align}
Moreover, by \eqref{11:45} and our choice of $\eta$, the sets $E_n$ have decreasing probability:
\begin{align}\label{429}
\prob(E_n) =  \prob(E_1)\prod_{k=2}^{n}  \prob(E_k\, \bigl|\, E_{k-1})\leq 2^{-n}.
\end{align}

Combining \eqref{S} and \eqref{429} we find that almost surely there exists an $n\in \N$ so that $\tau_n=\infty$. Consequently, not only is $u(t)$ almost surely global and satisfies \eqref{global prop}, but we also obtain the quantitative bound
\begin{align}\label{423}
\E\Bigl\{ \| u \|_{L^6_{t,x}([0,\infty)\times\R)}^p \Bigr\} \leq \sum_{n=1}^\infty (2n\eta)^p 2^{1-n} < \infty \qtq{for every} p<\infty.
\end{align}

We now turn to the scattering claim \eqref{eq:scattering}. For $t_0\in (0, \infty)$, we use Lemmas~\ref{L:Strichartz} and \ref{L:stochastic} together with \eqref{423} and the dominated convergence theorem to obtain
\begin{align*}
\E\, \Bigl[ \|e^{-it\Delta} u(t) &- e^{-it_0\Delta}u(t_0)\|_{C_tL_x^2([t_0, \infty)\times\R)}^2\Bigr]\\
&\lesssim \E\, \Bigl[ \||u|^4u\|_{L_{t,x}^{\frac65}([t_0, \infty)\times\R)}^2\Bigr] + \E\, \Bigl[ \||u|^2u\|_{L_{t,x}^2([t_0, \infty)\times\R)}^2\Bigr] \\
&\lesssim  \E\, \Bigl[ \|u\|_{L_{t,x}^6([t_0, \infty)\times\R)}^{10}\Bigr] + \E\, \Bigl[ \|u\|_{L_{t,x}^6([t_0, \infty)\times\R)}^{6}\Bigr] \to 0 \qtq{as} t_0\to \infty.
\end{align*}
In particular, we may choose an increasing sequence $t_n\in (0,\infty)$ so that 
\begin{align}\label{tn}
\E\, \Bigl[ \|e^{-it\Delta} u(t) &- e^{-it_n\Delta}u(t_n)\|_{C_tL_x^2([t_n, \infty)\times\R)}^2\Bigr]\leq 2^{-n},
\end{align}
which implies that the sequence $e^{-it_n\Delta}u(t_n)$ is Cauchy in $L^2(d\prob dx)$. Let $u_+$ denote the corresponding limit, that is,
\begin{align}\label{u+}
\lim_{n\to \infty} \E\, \Bigl[ \|e^{-it_n\Delta}u(t_n)-u_+\|_{L_x^2}^2\Bigr]=0.
\end{align}

If \eqref{eq:scattering} were to fail, then there would exist an event $E\subset \Omega$ of positive probability, a positive constant $\eps_0>0$, and a (random) sequence of times $s_m\to\infty$ so that 
\begin{align}\label{contra}
\|e^{-is_m\Delta}u(s_m)-u_+\|_{L_x^2}^2> \eps_0 \quad\text{on $E$}.
\end{align}
But then 
\begin{align*}
\eps_0&<\E\, \Bigl[ \|e^{-is_m\Delta}u(s_m)-u_+\|_{L_x^2}^2 \mathrm 1_E\Bigr]\\
&\leq 2\E\, \Bigl[ \|e^{-is_m\Delta}u(s_m)-e^{-it_n\Delta}u(t_n)\|_{L_x^2}^2 \mathrm 1_E\Bigr] + 2\E\, \Bigl[ \|e^{-it_n\Delta}u(t_n)-u_+\|_{L_x^2}^2\Bigr].
\end{align*}
By \eqref{u+}, for $n$ sufficiently large we must have
$$
\E\, \Bigl[ \|e^{-is_m\Delta}u(s_m)-e^{-it_n\Delta}u(t_n)\|_{L_x^2}^2 \mathrm 1_E\Bigr]>\tfrac14\eps_0,
$$
which contradicts \eqref{tn} for $m$ large. This completes the proof of \eqref{eq:scattering}.

It remains to prove continuous dependence on the initial data.  Given a pair of initial data satisfying
\begin{equation}\label{534}
\|u_0\|_{L_x^2}\leq m_* \qtq{and} \|v_0\|_{L_x^2}\le m_*,
\end{equation}
we write $u$ and $v$ for the corresponding (a.s. global) solutions to \eqref{eq:ItoNLS}.  We then define a sequence of stopping times via $\rho_0=0$ and 
$$
\rho_{j+1}:=\sup \bigl\{t\geq \rho_j: \|u\|_{L_{t,x}^6([\rho_j,t]\times\R)}^6 + \|v\|_{L_{t,x}^6([\rho_j,t]\times\R)}^6\leq \eta_1^6\bigr\},
$$
where $\eta_1>0$ is an absolute constant that will be determined shortly. Choosing $p=6$ in \eqref{423} and using the Markov inequality, we see that
\begin{equation}\label{542}
\prob\bigl( \rho_j<\infty \bigr) = \prob\bigl(  \|u\|_{L_{t,x}^6([0,\infty)\times\R)}^6 + \|v\|_{L_{t,x}^6([0,\infty)\times\R)}^6 > j\eta_1^6 \bigr)
	\lesssim \eta_1^{-6} j^{-1}.
\end{equation}

By the H\"older inequality, 
\begin{align*}
\bigl\||u|^4u&-|v|^4v\bigr\|_{L^{\frac65}_{t,x}([\rho_j,\rho_{j+1}]\times\R)}\\
&\lesssim \Bigl[\|u\|_{L^6_{t,x}([\rho_j,\rho_{j+1}]\times\R)}^4+\|v\|_{L^6_{t,x}([\rho_j,\rho_{j+1}]\times\R)}^4\Bigr]\|u-v\|_{L^6_{t,x}([\rho_j,\rho_{j+1}]\times\R)}\\
&\lesssim \eta_1^4\|u-v\|_{L^6_{t,x}([\rho_j,\rho_{j+1}]\times\R)},\\
\bigl\||u|^2u&-|v|^2v\bigr\|_{L^2_{t,x}([\rho_j,\rho_{j+1}]\times\R)}\\
&\lesssim \Bigl[\|u\|_{L^6_{t,x}([\rho_j,\rho_{j+1}]\times\R)}^2+\|v\|_{L^6_{t,x}([\rho_j,\rho_{j+1}]\times\R)}^2\Bigr]\|u-v\|_{L^6_{t,x}([\rho_j,\rho_{j+1}]\times\R)}\\
&\lesssim \eta_1^2\|u-v\|_{L^6_{t,x}([\rho_j,\rho_{j+1}]\times\R)}.
\end{align*}
Using Lemmas~\ref{L:Strichartz} and~\ref{L:stochastic} we then obtain
\begin{align}\label{4:02}
\E\Bigl[&\|u-v\|_{L^6_{t,x}([\rho_j,\rho_{j+1}]\times\R)}^6\Bigr] \notag\\
&\qquad \qquad\lesssim \E\Bigl[\|u(\rho_j)-v(\rho_j)\|_{L_x^2}^6\Bigr]  + (\eta_1^{24}+\eta_1^{12})\,\E\Bigl[\|u-v\|_{L^6_{t,x}([\rho_j,\rho_{j+1}]\times\R)}^6\Bigr] 
\end{align}
and similarly,
\begin{align}\label{4:03}
\E\Bigl[&\|u-v\|_{C_tL_x^2([\rho_j,\rho_{j+1}]\times\R)}^2\Bigr]\notag \\
&\qquad \qquad\lesssim \E\Bigl[\|u(\rho_j)-v(\rho_j)\|_{L_x^2}^2\Bigr]  + (\eta_1^{8}+\eta_1^{4})\,\E\Bigl[\|u-v\|_{L^6_{t,x}([\rho_j,\rho_{j+1}]\times\R)}^2\Bigr].
\end{align}
By choosing $\eta_1$ to be a sufficiently small absolute constant, we may absorb the last terms on the right-hand side of \eqref{4:02} into the left-hand side and so obtain
\begin{align}\label{4:04}
\E\Bigl[\|u-v\|_{L^6_{t,x}([\rho_j,\rho_{j+1}]\times\R)}^6\Bigr]
	&\lesssim \E\Bigl[\|u(\rho_j)-v(\rho_j)\|_{L_x^2}^6\Bigr].
\end{align}

The two inequalities \eqref{4:03} and \eqref{4:04} are the key facts needed to move forward. For the manipulations that remain, it is convenient to introduce random variables
\begin{align}\label{M&S}
M_j:=\|u-v\|_{C_tL_x^2([0,\rho_j]\times\R)} \qtq{and} S_j:=\|u-v\|_{L^6_{t,x}([0,\rho_j]\times\R)},
\end{align}
which represent the norms up to time $\rho_j$.  Note that 
\begin{align}\label{578}
M_0=\|u_0-v_0\|_{L_x^2(\R)} \qtq{and} M_j\leq 2 m_* \lesssim 1.
\end{align}
The latter bound is due to \eqref{534} and the conservation of mass.

Summing \eqref{4:04} and then using \eqref{578}, we have
\begin{align}\label{584}
\E\bigl[ S_{j}^6 \bigr] \lesssim j \E\bigl[ M_{j}^6 \bigr] \lesssim j \E\bigl[ M_{j}^2 \bigr] .
\end{align}
Combining \eqref{4:03}, \eqref{4:04}, and \eqref{578}, we obtain
\begin{align*}
\E\bigl[ M_{j+1}^2 \bigr]
&\lesssim \E\bigl[ M_{j}^2 \bigr] + \E\Bigl[\|u-v\|_{C_tL_x^2([\rho_j,\rho_{j+1}]\times\R)}^2\Bigr]\\
&\lesssim \E\bigl[ M_{j}^2 \bigr] +  \E\Bigl[\|u-v\|_{L^6_{t,x}([\rho_j,\rho_{j+1}]\times\R)}^2\Bigr]\\
&\lesssim \E\bigl[ M_{j}^2 \bigr] + \E\Bigl[\|u-v\|_{L^6_{t,x}([\rho_j,\rho_{j+1}]\times\R)}^6\Bigr]^{\frac13}\\
&\lesssim \E\bigl[ M_{j}^2 \bigr] + \E\bigl[ M_{j}^6 \bigr]^{\frac13}\\
&\lesssim \E\bigl[ M_{j}^2 \bigr] + \E\bigl[ M_{j}^2 \bigr]^{\frac13}.
\end{align*}
Together with \eqref{578}, this recurrence clearly shows
\begin{align}\label{587}
\E\bigl[ M_{j}^2 \bigr] \to 0 \qtq{as} \|u_0-v_0\|_{L_x^2(\R)} \to 0 \quad\text{for each $j\in\N$.}
\end{align}
Evidently, such convergence carries over to the Strichartz norm $S_j$ via \eqref{584}.  Only one thing is missing: Theorem~\ref{thm:smalldataglobal} guarantees convergence \emph{globally} in time.  To this end, we observe that for each $j$ we may bound
\begin{align*}
\prob\Bigl( \|u-v\|_{C_tL_x^2([0,\infty)\times\R)}> \eps \qtq{or}  \|u-v&\|_{L_{t,x}^6([0,\infty)\times\R)} > \eps\Bigr) \\[1ex]
&\leq \prob\bigl( \rho_j<\infty \bigr) + \eps^{-2} \E\bigl[M_{j}^2 \bigr] + \eps^{-6} \E\bigl[S_{j}^6 \bigr].
\end{align*}
In view of \eqref{542}, the first term may be made small by choosing $j$ large; the latter two terms can then be made small using \eqref{587} and \eqref{584}.
\qed


\begin{thebibliography}{99}

\bibitem{Ag}
G. P. Agrawal,
\emph{Nonlinear Fiber Optics, 6th ed.},
Academic Press, London, (2019).

\bibitem{Barab}
J. E. Barab,
\emph{Nonexistence of asymptotically free solutions for a nonlinear Schr\"odinger equation.}
J. Math. Phys. \textbf{25} (1984), 3270--3273.

\bibitem{dBD}
A. de Bouard and A. Debussche,
\emph{The nonlinear Schr\"odinger equation with white noise dispersion.}
J. Funct. Anal. \textbf{259} (2010), no. 5, 1300--1321.

\bibitem{BM}
Z. Brze\'zniak and A. Millet,
\emph{On the stochastic Strichartz estimates and the stochastic nonlinear Schr\"odinger equation on a compact Riemannian manifold.}
Potential Analysis \textbf{41} (2014), no. 2, 269--315.

\bibitem{dt}
A.~Debussche and Y.~Tsutsumi,
\emph{1D quintic nonlinear Schr\"odinger equation with white noise dispersion.}
J. Math. Pures Appl. (9) \textbf{96} (2011), no.~4, 363--376.

\bibitem{Dod}
B. Dodson,
\emph{Global well-posedness and scattering for the defocusing, $L^2$-critical, nonlinear Schr\"odinger equation when $d=1$.}
Am. J. Math. \textbf{138} (2016), no. 2, 531--569.

\bibitem{Dod-}
B. Dodson,
\emph{Global well-posedness and scattering for the mass critical nonlinear Schr\"odinger equation with mass below the mass of the ground state.}
Adv. Math. \textbf{285} (2015),  1589--1618.

\bibitem{G}
J. Garnier, 
\emph{Stabilization of dispersion-managed solitons in random optical fibers by strong dispersion management.}
Opt. Commun. \textbf{206} (2002), 411--438.

\bibitem{GA}
J. Garnier and F. Kh. Abdullaev,  
\emph{Modulational instability induced by randomly varying
coefficients for the nonlinear Schr\"odinger equation.}
Physica D. \textbf{145} (2000), 65--83.  

\bibitem{GinibreVelo}
J. Ginibre and G. Velo,
\emph{Smoothing properties and retarded estimates for some dispersive evolution equations.}
Comm. Math. Phys. \textbf{144} (1992), 163--188.

\bibitem{Sprinkled1}
B. Harrop-Griffiths, R. Killip, and M. Visan,
\emph{The nonlinear Schr\"odinger equation with sprinkled nonlinearity.}
Nonlinearity \textbf{38} (2025), no. 9, Paper No. 095020.

\bibitem{Sprinkled2}
B. Harrop-Griffiths, R. Killip, and M. Visan,
\emph{Scattering for the nonlinear Schr\"odinger equation with concentrated nonlinearity.}
Proc. Amer. Math. Soc. \textbf{154} (2026), no. 11, 4767--4780.

\bibitem{Sprinkled3}
B. Harrop-Griffiths and M. Ntekoume,
\emph{Homogenization for the nonlinear Schr\"odinger equation with sprinkled nonlinearity.}
Preprint, \texttt{arXiv:2505.00589}.


\bibitem{hornung}
F. Hornung,
\emph{The nonlinear stochastic Schr\"odinger equation via stochastic Strichartz estimates.}
J. Evol. Equ. \textbf{18} (2018), no.~3, 1085--1114.

\bibitem{KeelTao}
M. Keel and T. Tao,
\emph{Endpoint Strichartz estimates.} 
Amer. J. Math. \textbf{120} (1998), no. 5, 955--980.

\bibitem{M}
R. Marty, 
\emph{On a splitting scheme for the nonlinear Schr\"odinger equation in a random medium.}
Commun. Math. Sci. \textbf{4} (4) (2006), 679--705.

\bibitem{Ntek}
M. Ntekoume,
\emph{Homogenization for the cubic nonlinear Schr\"odinger equation on $\R^2$.}
Commun. Partial Differ. Equations \textbf{45} (2020), no. 11, 1561--1588.

\bibitem{Strichartz}
R. Strichartz,
\emph{Restrictions of Fourier transforms to quadratic surfaces and decay of solutions of wave equations.}
Duke Math. J. \textbf{44} (1977), no. 3, 705--714.

\end{thebibliography}
\end{document}